\documentclass[11pt]{amsart}

\usepackage{amssymb, textcomp, dsfont}
\usepackage[all]{xy}
\usepackage{hyperref}
\usepackage{aliascnt}
\usepackage{color}
\usepackage{soul}
\usepackage{mathtools,array}
\usepackage{tikz-cd}
\usepackage{lmodern}
\usepackage[inline]{enumitem}
\usepackage{xcolor}
\usepackage{comment}

\numberwithin{equation}{section}

\newtheorem{lma}{Lemma}[section]

\newaliascnt{thmCt}{lma}
\newtheorem{thm}[thmCt]{Theorem}
\aliascntresetthe{thmCt}

\newaliascnt{corCt}{lma}
\newtheorem{cor}[corCt]{Corollary}
\aliascntresetthe{corCt}

\newaliascnt{prpCt}{lma}

\aliascntresetthe{prpCt}

\newtheorem*{thm*}{Theorem}
\newtheorem*{cor*}{Corollary}
\newtheorem*{prp*}{Proposition}

\theoremstyle{definition}

\newaliascnt{pgrCt}{lma}
\newtheorem{pgr}[pgrCt]{}
\aliascntresetthe{pgrCt}

\newaliascnt{dfnCt}{lma}

\aliascntresetthe{dfnCt}

\newaliascnt{rmkCt}{lma}
\newtheorem{rmk}[rmkCt]{Remark}
\aliascntresetthe{rmkCt}

\newaliascnt{rmksCt}{lma}

\aliascntresetthe{rmksCt}

\newaliascnt{prblCt}{lma}

\aliascntresetthe{prblCt}

\newaliascnt{exaCt}{lma}
\newtheorem{exa}[exaCt]{Example}
\aliascntresetthe{exaCt}

\newaliascnt{exasCt}{lma}

\aliascntresetthe{exasCt}

\newaliascnt{conjCt}{lma}

\aliascntresetthe{conjCt}

\DeclareMathOperator{\Cu}{Cu}

\makeatletter

\newcommand{\Rmnum}[1]{\expandafter\@slowromancap\romannumeral #1@}
\makeatother

\SetLabelAlign{Center}{\makebox[2em]{#1}}
\newcommand{\beginEnumStatements}{\begin{enumerate}[label=(\arabic*),align=Center,leftmargin=*, widest=iiii]}
\newcommand{\beginEnumConditions}{\begin{enumerate}[label={\rm (\roman*)},align=Center, leftmargin=*, widest=iiii]}

\usepackage{stmaryrd}

\theoremstyle{plain}
\newcounter{thmintroctr}

\newtheorem{thmintro}[thmintroctr]{Theorem}
\newtheorem{corintro}[thmintroctr]{Corollary}

\theoremstyle{definition}
\newcounter{goalintroctr}

\begin{document}

\title[Analytic and algebraic Cuntz semigroups]{The analytic and algebraic Cuntz semigroups of a C*-algebra agree}

\author{Guillem Quingles}

\date{\today}

\address{Guillem~Quingles, 
Departament de Matem\`{a}tiques,
Universitat Aut\`{o}noma de Barcelona,
\linebreak 08193 Bellaterra, Barcelona, Spain}
\email{Guillem.Quingles@uab.cat}



\thanks{
The author was partially supported by the Spanish State Research Agency (grant No.\  PID2023-147110NB-I00), by the Comissionat per a Universitats i Recerca de la Generalitat de Ca\-ta\-lu\-nya (grant No.\ 2021-SGR-01015) and by the grant PRE2021-099580.
}

\begin{abstract}
We show that, for every C*-algebra $A$, the Cuntz semigroup $\mathrm{S}(A)$ of $A$ viewed as a ring, recently introduced by Antoine, Ara, Bosa, Perera and Vilalta, is isomorphic to the usual Cuntz semigroup $\mathrm{Cu}(A)$. Thus the Cuntz semigroup $\mathrm{Cu}(A)$ of a C*-algebra, although analytic in nature, is a purely algebraic invariant that only depends on its ring structure. As a first step, we show that every C*-algebra is stably normal, a ring-theoretic interpolation property which ensures that $\mathrm{S}(A)$ is an abstract Cuntz semigroup. We further prove that the algebraic and the C*-algebraic inductive limits of a system of C*-algebras have the same algebraic Cuntz semigroup, and deduce that $\mathrm{Cu}(A)$ is isomorphic to the algebraic Cuntz semigroup of the Pedersen ideal of $A$. 
\end{abstract}

\maketitle


\section{Introduction}

The Cuntz semigroup of a C*-algebra has become, over the last two decades, one of the central invariants in the structure and classification theory of these algebras. For a C*-algebra $A$ (that is, a norm-closed, self-adjoint subalgebra of the algebra of bounded linear operators on a complex Hilbert space), the original version of this invariant, denoted by $\mathrm{W}(A)$, was introduced by Cuntz in \cite{Cun78DimFct} to study dimension functions on simple C*-algebras, and it is constructed using positive elements in matrices over the algebra and a suitable comparison relation that extends Murray--von Neumann subequivalence of projections. In short, we say that $a$ is Cuntz subequivalent to $b$, written $a \precsim b$, provided $a$ can be approximated in norm, as closely as desired, by elements of the form $xby$. 

For a C*-algebra $A$, the modern version of this invariant, denoted by $\mathrm{Cu}(A)$, was introduced by Coward, Elliott and Ivanescu in \cite{CowEllIva08CuInv}. They described $\mathrm{Cu}(A)$ through a suitable equivalence relation on countably generated Hilbert $A$-modules, weaker than isomorphism, and showed that $\mathrm{Cu}(A) \cong \mathrm{W}(A \otimes \mathcal{K})$, where $\mathcal{K}$ is the algebra of compact operators on an infinite-dimensional separable Hilbert space. The semigroup $\mathrm{Cu}(A)$ can also be thought of as the completion of $\mathrm{W}(A)$; see \cite[Theorem 3.2.8]{AntPerThi14arX:TensorProdCu}. It was  shown in \cite{CowEllIva08CuInv} that $\mathrm{Cu}(A)$ belongs to the category, termed $\mathrm{Cu}$, whose objects are those positively ordered monoids in which increasing sequences have suprema, and where every element can be suitably approximated from below. These are called $\Cu$-semigroups; see Paragraph \autoref{pgr:Cu} for a precise formulation. Moreover, the assignment $A \mapsto \mathrm{Cu}(A)$ is a continuous functor; see \cite{CowEllIva08CuInv}, \cite[Corollary 3.2.9]{AntPerThi14arX:TensorProdCu}. 

Countably generated Hilbert modules over a C*-algebra $A$ may be thought of as the analytic analog of countably generated projective modules (see \cite{Bla98KThy} and \cite{Brown2025Projective}). Moreover, by Kasparov's Theorem (see \cite{Kasparov1980}), every countably generated Hilbert $A$-module is isometrically isomorphic to a complemented submodule of the standard Hilbert module $H_A$, the completion of $A^{(\mathbb{N})}$. With this analogy, Antoine, Ara, Bosa, Perera and Vilalta introduced in \cite{AntAraBosPerVil25}, for an arbitrary ring $R$, a positively ordered monoid $\mathrm{S}(R)$ built from an equivalence relation, weaker than isomorphism, on the class of countably generated projective modules, akin to the construction of the Cuntz semigroup of a C*-algebra using countably generated Hilbert modules.~The resulting invariant $\mathrm{S}(R)$, called the Cuntz semigroup of the ring $R$, also admits a picture in terms of sequences of matrices over the ring and a suitable comparison relation; see \cite[4.1]{AntAraBosPerVil25}. Since a general ring carries no topology, norm approximation has to be replaced by exact factorizations. One writes $x \precsim_1 y$ whenever $x = rys$ for some $r$ and $s$ in $R$. This relation is extended to sequences of arbitrary matrices by setting $(x_n)\precsim (y_n)$ if for any $n$, there is $m$ with $x_n\precsim_1 y_m$.~Then $\mathrm{S}(R)$ can be described as the monoid of classes of sequences $(x_n)$ in $M_\infty(R)$ satisfying $x_n = y_{n+1}x_{n+1}x_n$ for suitable $y_{n+1} \in M_\infty(R)$, where one antisymmetrizes the relation above. Every increasing sequence in $\mathrm{S}(R)$ has a supremum (see \cite[Lemma 4.3]{AntAraBosPerVil25}), but it is not known in general whether $\mathrm{S}(R)$ belongs to the category Cu. 

This question was considered in \cite{AntAraBosPerVil26}, where the authors introduced the class of (left) normal rings. We write $a \prec_l b$ if $ba = a$ for elements $a$ and $b$ in a ring $R$. Then $R$ is left normal if, whenever $a,b,c \in R$ satisfy $a \prec_l b \prec_l c$, there exist $d, e \in R$ such that $a \prec_l d \prec_l e \prec_l c$. 
This definition has a right analog, and if $R$ is left and right normal, we say that $R$ is normal. For unital rings, or for rings with an involution, being normal is equivalent to being left (right) normal.

We also say that $R$ is stably (left) normal if $M_n(R)$ is (left) normal for every $n$. It was shown that $\mathrm{S}(R)$ is an object in the category Cu whenever $R$ is stably left normal, and that the assignment $R \mapsto \mathrm{S}(R)$ is continuous on the class of such rings; see \cite[Theorem 7.8, Theorem 8.2]{AntAraBosPerVil26}. The class of stably left normal rings contains several important classes of rings; for instance, it contains all weakly semihereditary rings (\cite[Lemma 7.3]{AntAraBosPerVil26}). The notion of normality is studied in more depth in \cite{ACPQ}, where many other classes of rings satisfying it are given. In this paper, we prove:

\begin{thmintro}[cf. \ref{thm:cstarnormal}]
\label{thmintroA}
Every C*-algebra is stably normal. 
\end{thmintro}

Consequently, $\mathrm{S}(A)$ is a Cu-semigroup for every C*-algebra $A$, by \cite[Theorem 7.8]{AntAraBosPerVil26}. A natural question is then how $\mathrm{S}(A)$ and $\mathrm{Cu}(A)$ compare. The relation between them was studied in \cite[Theorem 7.6]{AntAraBosPerVil25}, where the authors showed that $\mathrm{Cu}(A)$ is a retract of $\mathrm{S}(A)$.~That is, there exists an ordered monoid morphism $\varphi\colon \mathrm{Cu}(A) \rightarrow \mathrm{S}(A)$ preserving suprema of increasing sequences and compact containment which admits a left inverse $\phi\colon \mathrm{S}(A) \rightarrow \mathrm{Cu}(A)$ that preserves suprema of increasing sequences. Whether $\mathrm{S}(A)$ and $\mathrm{Cu}(A)$ agree in general was left open in \cite{AntAraBosPerVil25}.

Using the ideas to prove Theorem~\ref{thmintroA}, we show that the maps $\varphi$ and $\phi$ are mutually inverse, and therefore:

\begin{thmintro}[cf. \ref{thm iso cuntz sg}]
\label{thmintroB} For every C*-algebra $A$, $\mathrm{Cu}(A)$ and $\mathrm{S}(A)$ are isomorphic as $\mathrm{Cu}$-semigroups. 
\end{thmintro}

Thus, the Cuntz semigroup of a C*-algebra depends only on its ring structure. We next study how this algebraic description behaves with respect to inductive limits. Given an inductive system of C*-algebras, one can consider its inductive limit both in the category of complex algebras and in the category of C*-algebras. The functor Cu is continuous with respect to C*-algebraic limits (see \cite{CowEllIva08CuInv}, \cite[Corollary 3.2.9]{AntPerThi14arX:TensorProdCu}). The functor S is continuous with respect to algebraic inductive limits of stably left normal rings (\cite[~Theorem~8.2]{AntAraBosPerVil26}), and in particular, by Theorem \ref{thmintroA}, of C*-algebras. Combining these facts with Theorem \ref{thmintroB} we show that the algebraic Cuntz semigroup does not distinguish between the two limits:

\begin{thmintro}[cf.~\ref{thm limit directe}]
\label{thmintroC}
Let $(A_\lambda,\alpha_{\mu,\lambda})_{\lambda\in\Lambda}$ be an inductive system of C*-algebras and $*$-homomorphisms. Then
\[
\mathrm{S}(\varinjlim A_\lambda)\cong\mathrm{S}(C^*\text{-}\varinjlim A_\lambda)\cong\Cu(C^*\text{-}\varinjlim A_\lambda),
\]
where $\varinjlim A_\lambda$ is the inductive limit in the category of complex algebras, and $C^*\text{-}\varinjlim A_\lambda$ is the inductive limit in the category of C*-algebras.
\end{thmintro}

As an application of Theorem \ref{thmintroC}, we show that the Cuntz semigroup of a C*-algebra can be computed from any dense local C*-subalgebra, and in particular from its Pedersen ideal.

\begin{corintro}[cf. \ref{cor cuntz sg de local C*-algebras}, \ref{cor cuntz and pedersen}]
\label{corintro} 
\leavevmode
\beginEnumConditions
\item Let $A$ be a local C*-algebra, and let $\overline{A}$ be its completion. Then $$\mathrm{S}(A) \cong \mathrm{Cu}(\overline{A}).$$
\item For any C*-algebra $A$, denote by $\mathrm{Ped} (A)$ its Pedersen ideal. Then
\[    \mathrm{S}(\mathrm{Ped}(A)) \cong  \mathrm{Cu}(A). 
\]
\end{enumerate}

\end{corintro}

This paper is organized as follows. In Section 2 we collect the notions and necessary material needed for the rest of the results. In Section 3 we prove Theorem \ref{thmintroA}. Section 4 is devoted to the proof of Theorem \ref{thmintroB}. Section 5 deals with inductive limits, and there we prove Theorem \ref{thmintroC} and Corollary \ref{corintro}. Finally, in Section 6, we interpret Theorem \ref{thmintroB} in terms of countably generated projective modules and Hilbert modules. In particular, for C*-algebras of stable rank one, we show that isomorphism classes of countably generated projective modules and of countably generated Hilbert modules form isomorphic monoids.

\section*{Acknowledgements}
I am deeply grateful to my PhD advisors, Pere Ara and Francesc Perera, for introducing me to these problems, for countless discussions, and for their generous guidance throughout this work.


\section{Preliminaries}

Throughout, rings are associative but not necessarily unital. Given a ring $R$, we denote by $M_\infty(R)$ the ring of $\mathbb{N}\times\mathbb{N}$ matrices over $R$ with only finitely many nonzero entries, and we regard $M_n(R)$ as a subring of $M_\infty(R)$ through the upper left corner, so that $M_\infty(R)=\bigcup_{n}M_n(R)$. Following [1, Paragraph~2.1], whenever we form a direct sum $x\oplus y$, the elements $x$ and $y$ are regarded as matrices of a specified size, say $x\in M_n(R)$ and $y\in M_m(R)$, and $x\oplus y=\operatorname{diag}(x,y)\in M_{n+m}(R)\subseteq M_\infty(R)$.

\begin{pgr}[The category Cu and abstract Cu-semigroups]
\label{pgr:Cu}
Let $S$ be a positively ordered monoid. For $x,y\in S$ we say that $x$ is \emph{compactly contained} in $y$, written $x\ll y$, if whenever $(y_n)$ is an increasing sequence in $S$ whose supremum exists and satisfies $y\leq\sup_n y_n$, there is $k$ with $x\leq y_k$. Following \cite{CowEllIva08CuInv}, $S$ is a Cu-\emph{semigroup} if it satisfies the following axioms: (O1) every increasing sequence in $S$ has a supremum; (O2) every element of $S$ is the supremum of a sequence $(x_n)$ with $x_n\ll x_{n+1}$ for all $n$; (O3) if $x'\ll x$ and $y'\ll y$, then $x'+y'\ll x+y$; (O4) if $(x_n)$ and $(y_n)$ are increasing, then $\sup_n(x_n+y_n)=\sup_n x_n+\sup_n y_n$. A Cu-\emph{morphism} between two Cu-semigroups is a positively ordered monoid morphism that preserves compact containment and suprema of increasing sequences. We denote the resulting category by $\mathrm{Cu}$.  
\end{pgr}

\begin{pgr}[The Cuntz semigroup of a C*-algebra]
\label{pgr:CuA}
Let $A$ be a C*-algebra and let $\mathcal{K}$ denote the algebra of compact operators over an infinite-dimensional separable Hilbert space. For $a,b\in(A\otimes\mathcal{K})_+$, $a$ is \emph{Cuntz subequivalent} to $b$, written $a\precsim b$, if there is a sequence $(r_n)$ in $A\otimes\mathcal{K}$ with $\|a-r_nbr_n^*\|\to 0$; we write $a\sim b$ if $a\precsim b$ and $b\precsim a$. The \emph{Cuntz semigroup} of $A$ is $\mathrm{Cu}(A) = (A \otimes \mathcal{K})_+/{\sim}$, ordered by $[a]\leq[b]$ if $a\precsim b$, and with addition $[a]+[b]=[a\oplus b]$, where $a \oplus b \in M_2(A \otimes \mathcal{K})$ is regarded as an element of $A \otimes \mathcal{K}$ via the isomorphism induced by an isomorphism $\mathcal{K} \otimes M_2 \cong \mathcal{K}$. It was shown in \cite{CowEllIva08CuInv} that the Cuntz semigroup of a C*-algebra is a Cu-semigroup, and every $^*$-homomorphism $f\colon A\to B$ induces a Cu-morphism $\mathrm{Cu}(f) \colon[a] \mapsto [(f\otimes\mathrm{id}_{\mathcal{K}})(a)]$. See \cite{AraPerTom11Cu} and \cite{GarPer26} for survey articles on the Cuntz semigroup of a C*-algebra.
\end{pgr}

\begin{pgr}[The Cuntz semigroup of a ring]
\label{pgr:SR}
Let $R$ be a ring. For $x,y\in M_\infty(R)$ we write $x\precsim_1 y$ if there are
$r,s\in M_\infty(R)$ with $x=rys$. Consider sequences $(x_n)_n$ in $M_\infty(R)$ such that for every $n$ there exists $y_{n+1}\in M_\infty(R)$ with $x_n=y_{n+1}x_{n+1}x_n$ (in particular, $x_n\precsim_1 x_{n+1}$). For two such sequences we set $(x_n)\precsim(y_m)$ if for every $n$ there is $m$ with $x_n\precsim_1 y_m$, and $(x_n)\sim(y_m)$ if $(x_n)\precsim(y_m)$ and $(y_m)\precsim(x_n)$. Then $\mathrm{S}(R)$ is the set of classes $[(x_n)]$, with the order induced by $\precsim$ and the addition $[(x_n)] +[(y_n)] = [(x_n \oplus y_n)]$. This is a positively ordered monoid. Note that any sequence $(x_n)$ in $M_\infty(R)$ with $x_{n+1}x_n=x_n$ for all $n$ defines an element of $\mathrm{S}(R)$, since then $x_n = x_{n+1}x_{n+1}x_n$. Conversely, by \cite[Corollary 4.14]{AntAraBosPerVil25}, every element of $\mathrm{S}(R)$ has a representative of this form. A ring homomorphism $f\colon R\to T$ induces a morphism of positively ordered monoids $\mathrm{S}(f)\colon\mathrm{S}(R)\to\mathrm{S}(T)$ given by $[(x_n)]\mapsto[(f(x_n))]$. By \cite[Theorems 6.4 and 7.8]{AntAraBosPerVil26}, $\mathrm{S}(R)$ is a Cu-semigroup whenever $R$ is stably left normal and $\mathrm{S}(f)$ is a Cu-morphism whenever $R$ and $T$ are stably left normal (see Paragraph \autoref{pgr:normal}).
\end{pgr}

\section{Normality of C*-algebras}

In this short section, we recall the concept of normality for rings, following \cite{AntAraBosPerVil26} in part.~The main result of the section establishes that all C*-algebras are stably normal; see Theorem \autoref{thm:cstarnormal}.

\begin{pgr}[Normal rings]
\label{pgr:normal}
Let $R$ be a ring. For $a,b\in R$ we write
\[
a\prec_l b \ \text{ if } \ a=ba,
\qquad\text{and}\qquad
a\prec_r b \ \text{ if } \ a=ab.
\]
For example, in $C_0(X)$ we have $a\prec_l b$ precisely when $b$ is identically $1$ on the closure of $\{t\in X: a(t)\neq 0\}$, so the conditions below are interpolation properties in the spirit of Urysohn's lemma. We say that $R$ is \emph{left normal} if, whenever $a,b,c\in R$ satisfy $a\prec_l b\prec_l c$, there exist $d,e\in R$ such that $a\prec_l d\prec_l e\prec_l c$. Observe that if $a \prec_l b$, then $a = bba$, and hence $a \precsim_1 b$. 

We say that $R$ is \emph{right normal} if the analogous condition holds for $\prec_r$, and that $R$ is \emph{normal} if it is both left and right normal. We also say that $R$ is \emph{stably (left) normal} if $M_n(R)$ is (left) normal for all $n$.

If $R$ is unital, then $a \prec_l b$ if and only if $1-b \prec_r 1-a$. Similarly, if $R$
has an involution, then $a\prec_l b$ if and only if $a^*\prec_r b^*$. Hence left and right normality are equivalent for unital rings and for $*$-rings, in particular for C*-algebras. 
\end{pgr}

\begin{rmk}
\label{rmk:terminology}
Stably left normal rings were termed just left normal in \cite[Definition~7.2]{AntAraBosPerVil26}, due to the nature of the Cuntz semigroup of a ring, which involves matrices of arbitrary size. In this paper we adopt the terminology of \cite{ACPQ}, to which we also refer the reader for a thorough discussion of the notion and examples of classes of rings satisfying it.  
\end{rmk}

\begin{lma}
\label{lma:contraction}
Let $A$ be a C*-algebra, and let $a\in A$. Then, the element $w:=2a^*a-a^*-a+1$ is invertible in $\tilde{A}$ and $h=aw^{-1}a^*\in A$ is a positive contraction.
\end{lma}
\begin{proof}
Note that $w$ may be written in two different ways:
\[
w=2a^*a-a^*-a+1=a^*a+(1-a)^*(1-a)=2(a-1/2)^*(a-1/2)+1/2.
\]
Thus $w$ is invertible and positive in $\tilde{A}$, hence $w^{-1}\in \tilde{A}$ and is also positive.

Now set $h=aw^{-1}a^*=aw^{-1/2}w^{-1/2}a^*$. Note that $h\in A$, and $h\geq 0$. Further, since $a^*a\leq w$, we get $w^{-1/2}a^*aw^{-1/2}\leq 1$ and therefore 
\[
\Vert h\Vert=\Vert w^{-1/2}a^*aw^{-1/2}\Vert\leq 1.\qedhere
\]
\end{proof}

\begin{rmk}
If $a$ is an idempotent, then the element $h = aw^{-1}a^*$ of Lemma \ref{lma:contraction} is precisely the range projection of $a$. Indeed, since $a^2 = a$, $h = aw^{-1}a^*$ gives $ah = h$, and $wa = a^*a$, so that $ha = aw^{-1}a^*a = aw^{-1}wa = a$. Moreover, $h^2 = (ha)w^{-1}a^* = aw^{-1}a^* = h$, so $h$ is a projection with $hA = aA$. Thus, Lemma \ref{lma:contraction} may be viewed as a version, for arbitrary elements, of the classical procedure that replaces an idempotent by a projection generating the same right ideal. 
\end{rmk}

We can now obtain one of the main results of this paper. Observe that this result implies in particular that, 
for a C*-algebra $A$, the monoid $\mathrm{S} (A)$ always belongs to the category $\Cu$ (by \cite[Theorem 7.8]{AntAraBosPerVil26}).

\begin{thm}
\label{thm:cstarnormal} Every C*-algebra is stably normal.
\end{thm}

\begin{proof}
Since matrices over C*-algebras are again C*-algebras, it suffices to show that any C*-algebra $A$ is normal. It also suffices to show that $A$ is left normal; see the comment in Paragraph \autoref{pgr:normal}. In the proof, we do not assume $A$ to be unital, and we pass to the unitization $\tilde{A}$ when necessary, but this is only a formal use.

Suppose that $a\prec_lb\prec_lc$, for elements $a,b,c\in A$ (so $a=ba$ and $b=cb$). We first construct a positive contraction $h$ such that $a\prec_lh\prec_lc$. 

Apply \autoref{lma:contraction} to $b$. Hence $h=bw^{-1}b^*\in A$ is a positive contraction, where $w=2b^*b-b^*-b+1$.

Now, we have $ch=cbw^{-1}b^*=bw^{-1}b^*=h$. Also, since 
\[
wa=b^*ba+(1-b^*)(1-b)a=b^*ba=b^*a
\]
we get $ha=bw^{-1}b^*a=bw^{-1}wa=ba=a$. Therefore $a\prec_l h\prec_l c$, as claimed.

To obtain the elements $d,e\in A$ satisfying $a=da$, $e=ce$, and $d=ed$, we choose continuous functions $f,g \colon [0,1] \rightarrow [0,1]$ such that $f(0)=g(0)=0$, $f(1)=g(1)=1$, and also $fg=g$. Let $e=f(h)$ and $d=g(h)$. Note that, since $f(0)=g(0)=0$, $e,d\in A$.

Now, $da=g(h)a=g(1)a=a$. We also have $ed=f(h)g(h)=g(h)=d$. Finally, $ce=cf(h)=f(h)=e$, as desired.
\end{proof}

\section{Cuntz semigroups of C*-algebras}

In this section, we show our second main result, stating that the algebraic Cuntz semigroup $\mathrm{S}(A)$ agrees with the
analytic Cuntz semigroup $\Cu (A)$. In particular, this shows that the analytic Cuntz semigroup $\Cu (A)$ is a purely algebraic invariant, since it only depends on the ring structure of $A$. 

\begin{lma} \label{lma representant de contraccions}
Let $A$ be a C*-algebra. Then every element in $\mathrm{S}(A)$ has a representative of the form $(h_n)$, where $h_n \in M_\infty(A)$ are positive contractions satisfying $h_{n+1}h_n = h_n$ for all $n \in \mathbb{N}$.  
\end{lma}

\begin{proof}
By \cite[Corollary 4.14]{AntAraBosPerVil25} every element of $\mathrm{S}(A)$ has a representative of the form $(x_n)$ with $x_{n+1}x_n=x_n$ for all $n\in \mathbb N$. We show that such a representative can be replaced by positive contractions. 

Apply \autoref{lma:contraction} to $x_{2n}$ for each $n \in \mathbb{N}$, and denote the resulting positive contraction by $h_n$. Since $x_{2n-1} \prec_l x_{2n} \prec_l x_{2n+1}$, we obtain as in the proof of Theorem \ref{thm:cstarnormal} that $$x_{2n-1} \prec_l h_n \prec_l x_{2n+1}.$$ 
Hence 
$$x_1 \prec_l h_1\prec_l x_{3} \prec_l h_2 \prec_l x_5 \prec_l \cdots $$
and thus $h_n\prec_l h_{n+1}$ for all $n\in \mathbb N$. It also follows that $(h_n)\sim (x_n)$ in $\mathrm{S}(A)$, as desired.
\end{proof}

Given $\varepsilon > 0$, we denote by $f_\varepsilon \in C([0, \infty))$ the continuous function which is 0 on $[0, \varepsilon)$, linear on $[\varepsilon, 2\varepsilon]$, and 1 elsewhere. Throughout, put $\varepsilon_n=2^{-n}$ for $n \geq 1$. Thus $f_{\varepsilon_n}(0) = 0$ and $f_{\varepsilon_n}(1) = 1$. 

\begin{lma} \label{lma cutoff}
Let $A$ be a C*-algebra and let $(h_n)$ be a sequence of positive contractions in $M_\infty(A)$ such that $h_{n+1}h_n=h_n$ for every $n \geq 1$. Then, for all $n, k \geq 1$, 
\begin{equation*} 
h_n \precsim_1 f_{\varepsilon_k}(h_{n+1}) \qquad \text{and} \qquad f_{\varepsilon_k}(h_n) \precsim_1 h_{n+1}\quad \text{ in } M_{\infty}(A).
\end{equation*}
\end{lma}

\begin{proof}
Fix $n,k\geq1$. Since $h_{n+1}h_n=h_n$ and $f_{\varepsilon_k}(1)=1$, continuous functional calculus gives $f_{\varepsilon_k}(h_{n+1})h_n=h_n.$ Consequently, $f_{\varepsilon_k}(h_{n+1})h_n^{1/2}=h_n^{1/2}$, and hence 
\[
 h_n=h_n^{1/2}f_{\varepsilon_k}(h_{n+1})h_n^{1/2}.
\]
This proves the first comparison.

For the second comparison, since the function $t\mapsto f_{\varepsilon_k}(t)^{1/2}$ vanishes at zero and again using $h_{n+1}h_n=h_n$ and continuous functional calculus, we obtain $h_{n+1}f_{\varepsilon_k}(h_n)^{1/2} = f_{\varepsilon_k}(h_n)^{1/2}.$ Therefore, 
\[
 f_{\varepsilon_k}(h_n)
 =f_{\varepsilon_k}(h_n)^{1/2}\,
   h_{n+1}\,
   f_{\varepsilon_k}(h_n)^{1/2},
\]
as required. Observe that all factors in these equalities belong to $M_\infty(A)$.
\end{proof}

It is shown in \cite[Theorem 7.6]{AntAraBosPerVil25} that $\mathrm{Cu}(A)$ is a retract of $\mathrm{S} (A)$ for any C*-algebra $A$. Concretely, two ordered monoid morphisms 
$$\phi \colon \mathrm{S}(A)\to \mathrm{Cu}(A) \quad \text{ and } \quad \varphi\colon \mathrm{Cu}(A) \to \mathrm{S}(A)$$
are constructed in the proof of \cite[Theorem 7.6]{AntAraBosPerVil25} with the following properties:
\begin{enumerate}
\item[(i)] $\varphi$ preserves suprema of increasing sequences and compact containment,
\item[(ii)] $\phi$ preserves suprema of increasing sequences,
\item[(iii)] $\phi \varphi = \mathrm{id}_{\mathrm{Cu}(A)}$.
\end{enumerate}

We now show that the above maps $\phi$ and $\varphi$ are indeed isomorphisms of Cuntz semigroups. Recall that, because of Theorem \autoref{thm:cstarnormal},  $\mathrm{S}(A) \in \Cu$, so both $\mathrm{S}(A)$ and  $\mathrm{Cu}(A)$ are Cu-semigroups.

\begin{thm} \label{thm iso cuntz sg}
For every C*-algebra $A$, the map
\begin{align*}
    \phi  \colon \mathrm{S}(A) & \longrightarrow \mathrm{Cu}(A), \\
 [(x_n)] & \longmapsto \sup_n[x_n^*x_n],
\end{align*}
is an isomorphism of $\Cu$-semigroups, that is, an isomorphism of positively ordered monoids that preserves compact containment and suprema of increasing sequences.
\end{thm}

\begin{proof}
Let $\varphi \colon \mathrm{Cu}(A)  \to \mathrm{S}(A)$ be the map defined in \cite[Theorem 7.6]{AntAraBosPerVil25}. Let us recall how it is defined. Let $H = \{ [x] \in \mathrm{Cu}(A) \colon x \in M_\infty(A)_+ \}$, which is a dense subsemigroup of $\mathrm{Cu}(A)$, in the sense that every $s \in \mathrm{Cu}(A)$ is the supremum of a sequence $(s_n)$ in $H$ with $s_n \ll s_{n+1}$ for all $n$. For $a \in M_\infty(A)_+$, we have that $\varphi([a]) = [(f_{\varepsilon_n}(a))_n]$. This gives a well-defined morphism of positively ordered monoids from $H$ to $\mathrm{S}(A)$. Then, for an arbitrary $s \in \mathrm{Cu}(A)$, write $s = \sup_n s_n$ with $s_n \in H$ and $s_n \ll s_{n+1}$, and set $\varphi(s) = \sup_n \varphi(s_n)$. 

Now, since both $\phi$ and $\varphi$ preserve suprema of increasing sequences, and $\phi \varphi = \mathrm{id}_{\Cu (A)}$, it suffices to show that $ \varphi \phi = \mathrm{id}_{\mathrm{S} (A)}$, since then preservation of compact containment is automatic. 

Hence, it is enough to show that for any $[(x_n)] \in \mathrm{S}(A)$, $\varphi \circ \phi ([(x_n)]) = [(x_n)]$. 
By Lemma \ref{lma representant de contraccions}, $[(x_n)] \in \mathrm{S}(A)$ has a representative of the form $(h_n)$ where $h_n \in M_\infty(A)$ are positive contractions satisfying $h_{n+1}h_n = h_n$ for all $n \in \mathbb{N}$. Note that $[h_n^2] = [h_n]$ in $\mathrm{Cu}(A)$, and hence $\phi([(h_n)]) = \sup_n[h_n]$. Moreover, by \cite[Lemma 2.10]{AntAraBosPerVil25}, $[h_n] \leq [h_{n+1}]$ in $\mathrm{Cu}(A)$. 

Since $\varphi$ preserves suprema of increasing sequences, and each $h_n$ belongs to $M_\infty(A)_+$, by the definition of $\varphi$ we have
\begin{equation*}
    \varphi(\phi([(h_n)]))= \varphi(\sup_n[h_n]) = \sup_n \varphi([h_n]) = \sup_n [(f_{\varepsilon_k}(h_n))_k].
\end{equation*}
By functional calculus, since $h_{n+1}h_n = h_n$ and $f_{\varepsilon_k}(1) = 1$ for all $k$, $f_{\varepsilon_{n+1}}(h_{n+1})h_n = h_n$. And since $f_{\varepsilon_{n}}(0) = 0$, again by functional calculus we obtain $f_{\varepsilon_{n+1}}(h_{n+1})f_{\varepsilon_{n}}(h_{n}) = f_{\varepsilon_{n}}(h_{n})$. Hence, $[(f_{\varepsilon_{n}}(h_{n}))]$ defines an element of $\mathrm{S}(A)$. 

Let us see that $\sup_n [(f_{\varepsilon_k}(h_n))_k] = [(f_{\varepsilon_{n}}(h_{n}))]$. Indeed, for each $n, k \geq 1$, Lemma \ref{lma cutoff} implies that $f_{\varepsilon_k}(h_n) \precsim_1 h_{n+1} \precsim_1 f_{\varepsilon_{n+2}}(h_{n+2})$. Thus, $\sup_n [(f_{\varepsilon_k}(h_n))_k] \leq [(f_{\varepsilon_{n}}(h_{n}))]$. 

For the converse inequality, let $(z_k)$ be a representative of $\sup_n [(f_{\varepsilon_k}(h_n))_k]$. For each $n$ we have $[(f_{\varepsilon_k}(h_n))_k] \leq [(z_k)]$. Hence, there is some $m$ such that $f_{\varepsilon_n}(h_n) \precsim_1 z_m$, and therefore $[(f_{\varepsilon_n}(h_n))]\le\sup_n[(f_{\varepsilon_k}(h_n))_k]$.

Finally, another application of Lemma \ref{lma cutoff} gives us that $h_n \precsim_1 f_{\varepsilon_{n+1}}(h_{n+1})$ and $f_{\varepsilon_{n}}(h_{n}) \precsim_1 h_{n+1}$, which shows that $[(f_{\varepsilon_{n}}(h_{n}))] = [(h_n)]$. This completes the proof. 
\end{proof}

\section{Inductive limits}

In this section we study how the Cuntz semigroup of a ring behaves with respect to inductive limits of C*-algebras. Recall that the functor Cu is continuous, that is, it preserves inductive limits of C*-algebras; see \cite{CowEllIva08CuInv} and \cite[Corollary 3.2.9]{AntPerThi14arX:TensorProdCu}. On the algebraic side, the functor $\mathrm{S}$ preserves inductive limits of stably left normal rings (see \cite[~Theorem 8.2]{AntAraBosPerVil26}), and therefore, by Theorem \ref{thm:cstarnormal}, it preserves algebraic inductive limits of C*-algebras. Using these facts, we show in Theorem~\ref{thm limit directe} that given an inductive system of C*-algebras, its direct limit in the category of complex algebras and its direct limit in the category of C*-algebras have the same Cuntz semigroup, and that it agrees with the usual Cuntz semigroup of the C*-algebraic limit. We recall below the construction of inductive limits for C*-algebras. This is of course well known, but the maps involved will be essential in Theorem \autoref{thm limit directe}.

\begin{pgr}[Inductive limits] \label{pgr inductive limits}
Let $\Lambda$ be a directed set and let $(A_{\lambda}, \alpha_{\mu, \lambda})_{\lambda \in \Lambda}$ be an inductive system of C*-algebras (so we have $*$-homomorphisms $\alpha_{\mu, \lambda}\colon A_\lambda\to A_\mu$, whenever $\lambda\leq \mu$). Let $R$ be the direct limit of this system in the category of $*$-algebras, and for each $\lambda \in \Lambda$, let $\alpha^0_{\lambda} \colon A_\lambda \rightarrow R$ be the natural limit map. For every $a \in A_\lambda$, define the seminorm 
\begin{equation*}
    \|\alpha^0_\lambda(a)\| = \inf_{\lambda \leq \mu} \|\alpha_{\mu, \lambda}(a)\|,
\end{equation*}
which induces a seminorm $\| \cdot \|$ in $R$. Set $N = \{ a \in R \colon \|a\| = 0 \}$, which is a $*$-ideal of $R$. The limit for the system $(A_{\lambda}, \alpha_{\mu, \lambda})_{\lambda \in \Lambda}$ in the category of C*-algebras is the completion $A$ of $R/N$ with respect to $\|\cdot\|$, with the $*$-algebra operations induced by the ones in $R$. If
\begin{equation*}
    \pi \colon R \longrightarrow R/N, \qquad \iota \colon R/N \longrightarrow A
\end{equation*}
are the natural maps, the limit maps of the inductive system in the category of C*-algebras are precisely $\alpha_\lambda = \iota\circ \pi \circ \alpha^0_\lambda \colon A_\lambda \rightarrow A$.  
\end{pgr}

\begin{thm} \label{thm limit directe}
Let $(A_{\lambda}, \alpha_{\mu, \lambda})_{\lambda \in \Lambda}$ be a direct system of C*-algebras and $*$-\hspace{0pt}homomorphisms. Let $R$ be its direct limit as $*$-algebras and $A$ be its direct limit as C*-algebras. Using the notation of Paragraph \ref{pgr inductive limits}, the canonical maps $\pi \colon R \longrightarrow R/N$, $\iota \colon R/N \longrightarrow A$ induce isomorphisms in $\mathrm{Cu}$ 
\begin{equation*}
    \mathrm{S}(R) \xrightarrow{\mathrm{S}(\pi)} \mathrm{S}(R/N) \xrightarrow{\mathrm{S}(\iota)} \mathrm{S}(A).
\end{equation*}
In particular, $\mathrm{S}(R) \cong \mathrm{Cu}(A)$. 
\end{thm}

\begin{proof}
Given a C*-algebra $B$, we denote by $\phi_B$  the map from $\mathrm{S}(B)$ to $\mathrm{Cu}(B)$ given by $[(x_n)] \mapsto \sup_n [x_n^*x_n]$, which is a $\mathrm{Cu}$-isomorphism by Theorem \ref{thm iso cuntz sg}. We also denote by $\varphi_B$ the inverse of $\phi_B$. 

Now, since each C*-algebra $A_\lambda$ is stably normal, as seen in Theorem \ref{thm:cstarnormal}, the direct limit $R$ is stably left normal and the direct limit in $\mathrm{Cu}$ of the system $(\mathrm{S}(A_\lambda), \mathrm{S}(\alpha_{\mu, \lambda}))_{\lambda \in \Lambda}$ is $\mathrm{S}(R)$, with canonical maps $(\mathrm{S}(\alpha^0_\lambda))_\lambda$; see \cite[Theorem 8.2]{AntAraBosPerVil26}. On the other hand, $\mathrm{Cu}(A)$ is the direct limit of the system $(\mathrm{Cu}(A_\lambda), \mathrm{Cu}(\alpha_{\mu, \lambda}))_{\lambda \in \Lambda}$, with canonical maps $(\mathrm{Cu}(\alpha_\lambda))_\lambda$; see \cite[Corollary 3.2.9]{AntPerThi14arX:TensorProdCu}.

If $f \colon B \rightarrow C$ is a $*$-homomorphism of C*-algebras, it is easy to check that $\phi_C \circ \mathrm{S}(f) = \mathrm{Cu}(f) \circ \phi_{B}$, and hence also $\varphi_C \circ \mathrm{Cu}(f) = \mathrm{S}(f) \circ \varphi_B$. Hence, for $\lambda \leq \mu$, 
\begin{equation*}
    \mathrm{Cu}(\alpha_\mu) \circ \phi_{A_\mu} \circ \mathrm{S}(\alpha_{\mu, \lambda}) = \mathrm{Cu}(\alpha_\mu) \circ \mathrm{Cu}(\alpha_{\mu,\lambda})\circ \phi_{A_\lambda} = \mathrm{Cu}(\alpha_\lambda) \circ \phi_{A_\lambda},
\end{equation*}
and by the universal property of $\mathrm{S}(R)$, there is a unique $\mathrm{Cu}$-morphism $\Phi \colon \mathrm{S}(R) \rightarrow \mathrm{Cu}(A)$ such that $\Phi \circ \mathrm{S}(\alpha^0_\lambda) = \mathrm{Cu}(\alpha_\lambda) \circ \phi_{A_\lambda}$.
Similarly, for $\lambda \leq \mu$ we have
\begin{equation*}
    \mathrm{S}(\alpha^0_\mu) \circ \varphi_{A_\mu} \circ \mathrm{Cu}(\alpha_{\mu, \lambda}) = \mathrm{S}(\alpha^0_\mu) \circ \mathrm{S}(\alpha_{\mu, \lambda}) \circ \varphi_{A_\lambda} = \mathrm{S}(\alpha^0_\lambda) \circ \varphi_{A_\lambda}.
\end{equation*}
Hence the Cu-morphisms $\mathrm{S}(\alpha^0_\lambda) \circ \varphi_{A_\lambda}$ are compatible with the system and the universal property of $\mathrm{Cu}(A)$ gives a unique $\mathrm{Cu}$-morphism $\Psi \colon \mathrm{Cu}(A) \rightarrow \mathrm{S}(R)$ such that $\Psi \circ \mathrm{Cu}(\alpha_\lambda) = \mathrm{S}(\alpha^0_\lambda) \circ \varphi_{A_{\lambda}}$. It is easy to check that $\Phi \circ \Psi = \mathrm{id}_{\mathrm{Cu}(A)}$ and $\Psi \circ \Phi = \mathrm{id}_{\mathrm{S}(R)}$, and so, $\Phi$ and $\Psi$ are isomorphisms in Cu. 

Now, since $\alpha_\lambda = \iota \circ \pi \circ \alpha^0_\lambda$, 
\begin{equation*}
    \phi_A \circ \mathrm{S}(\iota \circ \pi) \circ \mathrm{S}(\alpha^0_\lambda) = \phi_A \circ \mathrm{S}(\alpha_\lambda) =  \mathrm{Cu}(\alpha_\lambda) \circ \phi_{A_\lambda} = \Phi \circ \mathrm{S}(\alpha_\lambda^0),  
\end{equation*}
by the universal property, $\phi_A \circ \mathrm{S}(\iota\circ\pi) = \Phi$, and hence, $\mathrm{S}(\iota\circ\pi) = \varphi_A \circ \Phi$, which is an isomorphism in Cu. This proves, for an arbitrary direct system of C*-algebras, that the canonical map from its algebraic direct limit to its C*-algebraic direct limit induces an isomorphism under S.

To end the proof, for each $\lambda$ set $B_\lambda = \alpha_\lambda(A_\lambda) \subseteq A$. Each $B_\lambda$ is a C*-subalgebra of $A$, since it is the image of a $*$-homomorphism between C*-algebras. Moreover, the $B_\lambda$ with the inclusion maps form a direct system of C*-algebras with direct limit $\cup_\lambda B_\lambda = \iota(R/N) \cong R/N$ and C*-algebraic direct limit $A$. Applying the conclusion already proved for the canonical map between the two limits to this new system, we obtain that $\mathrm{S}(\iota) \colon \mathrm{S}(R/N) \rightarrow \mathrm{S}(A)$ is an isomorphism in Cu, and hence also $\mathrm{S}(\pi) = \mathrm{S}(\iota)^{-1} \circ \mathrm{S}(\iota \circ \pi)$.
\end{proof}

As an application of Theorem \ref{thm limit directe}, we show that the Cuntz semigroup of a C*-algebra can be computed from any dense local C*-subalgebra, and in particular from its Pedersen ideal, see Corollaries \ref{cor cuntz sg de local C*-algebras} and \ref{cor cuntz and pedersen}. We recall below the notion of local C*-algebra.

\begin{pgr}[Local C*-algebras]
\label{pgr:local}
Recall that a pre-C*-algebra $A$ is a complex $*$-algebra together with a C*-norm. Such a norm is automatically submultiplicative and the involution becomes isometric; see \cite[Theorem 9.5.14, p. 956]{Pal01BAlg2}. Every pre-C*-algebra $A$ may be embedded as a dense sub-$*$-algebra in its completion $\overline{A}$, which is a C*-algebra. A \emph{local} C*-algebra is a pre-C*-algebra that has a family of complete, $*$-invariant subalgebras $A_i\subset A$ such that for all $i, j$, there is $k$ with $A_i\cup A_j\subset A_k$, and with $A=\cup_i A_i$ (observe that each $A_i$ is a C*-algebra); see \cite[2.2.1]{AntPerThi14arX:TensorProdCu}. We have that for any finite subset $F$ of $A$, the C*-algebra $C^*(F)$, viewed inside $\overline{A}$, is actually contained in $A$.
\end{pgr}

\begin{cor} \label{cor cuntz sg de local C*-algebras}
Let $A$ be a local C*-algebra and $\overline{A}$ its completion. Then $$\mathrm{S}(A) \cong \mathrm{S}(\overline{A}) \cong \mathrm{Cu}(\overline{A}).$$ 
\end{cor}

\begin{proof}
Write $A=\bigcup_\lambda A_\lambda$ as a directed union of C*-subalgebras. With inclusions as connecting maps, this system has algebraic limit $A$ and C*-algebraic limit $\overline{A}$. Hence, by Theorems \ref{thm limit directe} and \ref{thm iso cuntz sg}, respectively,
\[
    \mathrm{S}(A)
    \cong \mathrm{S}(\overline{A})
    \cong \mathrm{Cu}(\overline{A}).\qedhere
\]
\end{proof}

\begin{cor} \label{cor cuntz and pedersen}
For a C*-algebra $A$, 
\[    \mathrm{S}(\mathrm{Ped}(A)) \cong \mathrm{S}(A) \cong \mathrm{Cu}(A). 
\]
\end{cor}

\begin{proof}
The Pedersen ideal has the property that every finite subset generates a C*-subalgebra still contained in the Pedersen ideal, see \cite[Proposition 5.6.2]{Ped79}. Thus
\[
\mathrm{Ped}(A) = \bigcup_{\substack{F\subseteq\mathrm{Ped}(A)\\F\text{ finite}}}
C^*(F)
\]
is a directed union of C*-subalgebras, and its norm closure is \(A\). By Corollary \ref{cor cuntz sg de local C*-algebras} we get the result. 
\end{proof}

\begin{exa}
As an immediate consequence of Corollary \ref{cor cuntz and pedersen}, we obtain that $\mathrm{S}(C_c(X)) \cong \mathrm{Cu}(C_0(X))$ for any locally compact Hausdorff space $X$. 
\end{exa}

\section{Projective modules and Hilbert modules}

The analytic Cuntz semigroup $\mathrm{Cu}(A)$ of a C*-algebra $A$ can be described through countably generated Hilbert $A$-modules (see Paragraph \ref{pgr hilbert C*-modules}), and the algebraic Cuntz semigroup $\mathrm{S}(R)$ can also be described using countably generated projective modules (see Paragraph \ref{pgr CP(R)}). In this section, we follow \cite[Proposition 7.8]{AntAraBosPerVil25} and reformulate Theorem \ref{thm iso cuntz sg} in terms of the module pictures.    

\begin{pgr}[$\mathrm{CP}(R)$] \label{pgr CP(R)}
Let $R$ be an arbitrary ring, and let $R^+ = \mathbb{Z}\oplus R$ be the Dorroh extension of $R$, so that $R$ sits as a two-sided ideal of $R^+$. Let $\mathcal{CP}(R)$ denote the class of all countably generated projective unital right $R^+$-modules $P$ such that $P = PR$. When $R$ is unital, $\mathcal{CP}(R)$ is simply the class of countably generated projective right $R$-modules. Given $P, Q \in \mathcal{CP}(R)$, we say that $P$ is \emph{Cuntz subequivalent} to $Q$, and write $P \precsim Q$, if, for every finitely generated submodule $X$ of $P$, the inclusion of $X$ into $P$ factors through $Q$, that is, if there are $R^+$-module homomorphisms $\phi\colon X \rightarrow Q$ and $\psi\colon Q \rightarrow P$ such that $\psi\circ\phi$ is the inclusion $X \hookrightarrow P$. Then $P$ and $Q$ are \emph{Cuntz equivalent}, in symbols $P \sim Q$, provided $P \precsim Q$ and $Q \precsim P$, and we denote by $\mathrm{CP}(R) = \mathcal{CP}(R)/{\sim}$. For modules $P, Q \in \mathcal{CP}(R)$, define $[P] + [Q] = [P \oplus Q]$. It was proved in \cite[Lemma 4.5, Theorem 4.10, Theorem 4.13]{AntAraBosPerVil25} that $\mathrm{CP}(R)$ equipped with the sum defined above and the order induced by $\precsim$ is a positively ordered commutative monoid, and that there is an isomorphism
\[
\gamma_a\colon\mathrm{S}(R)\overset{\cong}{\longrightarrow}\mathrm{CP}(R).
\]

Moreover, every $P\in\mathcal{CP}(R)$ is isomorphic to a module of the form $\bigcup_n x_nR^{(\mathbb N)}$, where $(x_n)$ is a sequence in $M_\infty(R)$ with $x_{n+1}x_n=x_n$ for all $n$; see [1, Lemma~4.12 and the proof of Theorem~4.13].

We denote by $V^*(R)$ the set of isomorphism classes $[P]_{\cong}$ of modules $P\in\mathcal{CP}(R)$. This is a commutative monoid with the addition $[P]_{\cong} +[Q]_{\cong}=[P\oplus Q]_{\cong}$. When $R$ is unital, $V^*(R)$ is the usual monoid of isomorphism classes of countably generated projective right $R$-modules. Isomorphic modules are Cuntz equivalent, hence there is a canonical surjective monoid homomorphism $V^*(R)\longrightarrow \mathrm{CP}(R)$ given by $[P]_{\cong}\longmapsto [P]$.
\end{pgr}

\begin{pgr}[Hilbert C*-modules] \label{pgr hilbert C*-modules}
Let $A$ be a C*-algebra, and let $\mathcal{CH}(A)$ denote the class of countably generated Hilbert $A$-modules. Recall that the standard Hilbert $A$-module $H_A$ is the completion of $A^{(\mathbb{N})}$, and that every module in $\mathcal{CH}(A)$ is isometrically isomorphic to a complemented submodule of $H_A$ by Kasparov's Theorem (see \cite{Kasparov1980}).

For Hilbert $A$-modules $X\subseteq Y$, we say that $X$ is \emph{compactly contained} in $Y$ if there exists a self-adjoint $\theta\in\mathcal{K}(Y)$ such that $\theta|_X=\mathrm{id}_X$, where $\mathcal{K}(Y)$ denotes the compact operators on $Y$. We write $X\precsim Y$, and say that $X$ is \emph{Cuntz subequivalent} to $Y$, if every compactly contained submodule of $X$ is isometrically isomorphic to a compactly contained submodule of $Y$, and we say $X$ and $Y$ are \emph{Cuntz equivalent}, written $X\sim Y$, if $X\precsim Y$ and $Y\precsim X$. The monoid $\mathrm{CH}(A)$ consists of the Cuntz equivalence classes, with addition induced by direct sums. By \cite{CowEllIva08CuInv}, there is a Cu-isomorphism
\begin{align*}
\gamma_c\colon\mathrm{Cu}(A)&\overset{\cong}{\longrightarrow}\mathrm{CH}(A), \\
[a]&\longmapsto[\overline{a(H_A)}],
\end{align*}
where $a\in(A\otimes\mathcal{K})_+$ and we use the isomorphism $A\otimes\mathcal{K}\cong\mathcal{K}(H_A)$ (see e.g. \cite[Proposition 3.15(iii)]{AraPerTom11Cu}). 
\end{pgr}

\begin{cor} \label{cor module picture}
Let $A$ be a C*-algebra. Using the notation in Paragraphs \ref{pgr CP(R)} and \ref{pgr hilbert C*-modules}, the map
\[
\widetilde{\phi}:=\gamma_c\circ\phi\circ\gamma_a^{-1}
\colon\mathrm{CP}(A)\longrightarrow\mathrm{CH}(A)
\]
is an isomorphism in $\mathrm{Cu}$. More precisely, let $P$ be an object in $\mathcal{CP}(A)$, and let $(x_n)$ be a sequence in $M_\infty(A)$ such that $x_{n+1}x_n=x_n$ for every $n\geq 1$ and 
\[
P\cong Q:=\bigcup_{n=1}^\infty x_n A^{(\mathbb N)}.
\]
Then
\[
\widetilde{\phi}([P])
=\widetilde{\phi}([Q])
=[\overline{Q}],
\]
where $\overline{Q}$ is the Hilbert $A$-module obtained by taking the closure of $Q$ in $H_A$.
\end{cor}

\begin{proof}
By Theorem \ref{thm iso cuntz sg}, the morphism $\phi\colon \mathrm{S}(A)\to\mathrm{Cu}(A)$ is an isomorphism in $\mathrm{Cu}$, as well as $\gamma_a\colon \mathrm{S}(A)\to\mathrm{CP}(A)$ and $\gamma_c\colon\mathrm{Cu}(A)\to\mathrm{CH}(A)$, so $\widetilde{\phi}$ is clearly an isomorphism in $\mathrm{Cu}$. The explicit description of $\widetilde{\phi}$ is \cite[Proposition 7.8]{AntAraBosPerVil25}.
\end{proof}

\begin{pgr}[Stable rank one]
Following Bass (see \cite{Bas64}), recall that a unital ring $R$ has \emph{stable rank one} if, whenever $a, b \in R$ satisfy $Ra + Rb = R$, there exists $y \in R$ such that $R(a + yb) = R$. Vaserstein extended this notion to arbitrary rings, see \cite{Vaserstein84StRangeCond}:  an arbitrary ring $R$ has stable rank one if, whenever $a, b , x \in R^+$ satisfy $a - 1 \in R$ and $xa + b = 1$, there is some $y \in R$ such that $a + yb$ is invertible in $R^+$. This agrees with Bass's definition when $R$ is unital. 

If $R$ has stable rank one, it was shown in \cite[Theorem 4.9]{APQ26} that for $P, Q \in \mathcal{CP}(R)$, $P \precsim Q$ is equivalent to $P$ being isomorphic to a pure submodule of $Q$, and $P \sim Q$ if and only if $P \cong Q$. Recall that a submodule $N$ of a right module $M$ is pure if the induced map $N \otimes L \rightarrow M \otimes L$ is injective for every left module $L$. When $M$ is projective, this is equivalent to $N$ being locally split in $M$, that is, for every finitely generated submodule $X$ of $N$ there is a module homomorphism $\sigma\colon M \rightarrow N$ such that $\sigma(x) = x$ for all $x \in X$. 

On the C*-algebraic side, Rieffel introduced the topological stable rank of a C*-algebra; see \cite{Rie83}. In particular, a C*-algebra $A$ has stable rank one if the invertible elements are dense in $A$, when $A$ is unital, or in its minimal unitization $\tilde{A}$, otherwise. This notion agrees with the algebraic one, see \cite{HV84}. If $A$ has stable rank one, then Cuntz subequivalence between countably generated Hilbert $A$-modules $X$ and $Y$ is equivalent to $X$ being isomorphic to a submodule of $Y$, and Cuntz equivalence amounts to isomorphism; see \cite[Theorem 3]{CowEllIva08CuInv}. 

Combining these facts and Corollary \ref{cor module picture}, we obtain the following: 
\end{pgr}

\begin{cor} 
Let $A$ be a C*-algebra with stable rank one. For $P, Q \in \mathcal{CP}(A)$ write $P \cong \bigcup_{n}x_nA^{(\mathbb{N})}$ and $Q \cong \bigcup_{n}y_nA^{(\mathbb{N})}$ with $x_n, y_n \in M_\infty(A)$ satisfying $x_{n+1}x_n = x_n$ and $y_{n+1}y_n = y_n$ for all $n$. Let $\overline{P}$ and $\overline{Q}$ denote the closures of $\bigcup_{n}x_nA^{(\mathbb{N})}$ and $\bigcup_{n}y_nA^{(\mathbb{N})}$ in $H_A$, respectively. Then 
\begin{enumerate}[label=\rm{(\roman*)}]
\item $P$ is isomorphic to a pure submodule of $Q$ if and only if $\overline{P}$ is isomorphic to a submodule of $\overline{Q}$.
\item $P \cong Q$ if and only if $\overline{P} \cong \overline{Q}$.   
\item Every countably generated Hilbert $A$-module is isomorphic to $\overline{P}$ for some $P \in \mathcal{CP}(A)$.
\end{enumerate}
In particular, $V^*(A)$ and $\mathrm{CH}(A)$ are isomorphic as commutative monoids.
\end{cor}

\section*{AI Statement}
Generative AI was not used in any way to prove or discover any of the results
in this paper.


\end{document}